\documentclass[12pt]{article}
\usepackage{amssymb}
\usepackage{amsmath}
\usepackage{graphicx}

\usepackage[a4paper,margin=.75in]{geometry}
\usepackage{amsmath,amssymb,amsthm}
\usepackage{microtype}
\usepackage{tikz}

\newtheorem{theorem}{Theorem}
\newtheorem{lemma}{Lemma}

\newtheorem{conjecture}[theorem]{Conjecture}

\newtheorem{corollary}[theorem]{Corollary}

\title{On Formulas and Bounds for Chebyshev Permutation Arrays}
\author{Z. Baker\thanks{
Department of Computer Science,
University of Texas at Dallas,
Box 830688,
Richardson, TX 75083
USA.},
S. Bereg$^*$,  Z. Miller\thanks{
Department of Mathematics,
Miami University,
Oxford, Ohio, 45056 
USA.}, and I. H. Sudborough$^*$ }
\date{December 2026
}

\begin{document}

\maketitle

\begin{abstract}

Let $P(n,d)$ be the maximum size of any set  (array) of length n permutations with pairwise Chebyshev distance $d$. $P(n,d)$ has been the subject of previous research, motivated by issues in applications of error correcting codes and recharging in flash memories.
We describe and prove a formula $P(2d,d) =  \binom{2d}{d}$, for all $d \ge 2$, and give several improved bounds for $P(n,d)$.

\end{abstract}

\section{Introduction}

A {\it permutation} $\sigma$ on $[n]$ is a one to one and onto map $\sigma: \{1,2,   \dots  n\} \rightarrow  \{1,2,   \dots  n\}$.  Such a $\sigma$ will be denoted
as a string $\sigma =\sigma_1 \sigma_2 \dots \sigma_n$, where $\sigma_{i} = \sigma(i)$ for $1\le i\le n$.  A set $A$ of permutations on $n$ symbols will be called a {\it permutation array on $n$ symbols}, and will be 
viewed as a matrix having $n$ columns, whose rows are the permutations in the set.

In \cite{BHMS24} \cite{BMS2025} and
\cite{Klove10} studies of permutation arrays under the Chebyshev metric were presented. This complemented many studies of permutation arrays under other metrics, such as the Hamming metric  \cite{bls17} \cite{bls-18}
\cite{chu2004}, Kendall $\tau$  metric \cite{buzaglo,Jiang}, and several others \cite{Deza2}.
The use of the Chebyshev metric was motivated by applications of error correcting codes and recharging in flash memories \cite{Jiang}. 

The flash memory application is based on a rank-modulation scheme \cite{Jiang}, which eliminates the need to use
absolute values of cell levels in storing information. Instead,
relative ranks are used. The data is coded by permutations of a finite number of ranks.

Let $\pi = \pi_1 \pi_2 \dots \pi_n$ and $\sigma =\sigma_1 \sigma_2 \dots \sigma_n$ be two permutations in a permutation array $A$ on $n$ symbols. 
The Chebyshev distance $d(\pi,\sigma)$ between $\pi$ and $\sigma$, is defined by

\begin{center}
$d(\pi,\sigma)$ = $\max\{|\pi_i - \sigma_i| ~|~ 1 \le i \le n \}$.
\end{center}

\noindent We then define the Chebyshev distance $d(A)$ of $A$, to be 

\begin{center}
$d(A) = \min\{d(\pi,\sigma) ~|~ \pi, \sigma \in A, \pi \neq \sigma \}$.
\end{center}
 
\noindent We let $P(n,d)$ denote the maximum number of rows in any permutation array on $n$ symbols satisfying $d(A) = d$.

Some of our results appeared in an extended abstract entitled "On Finding Optimum Permutation Arrays for Chebyshev Distances" presented by the current authors at the 27th China-Japan Conference on Discrete and Computational Geometry, Graphs, and Games \cite{CJG2025}.
Our current 
Theorem \ref{thm:diagonal} was listed there as a conjecture.

 \section{Formulas and Bounds for {\bf $P(n,d)$}}
 
 In \cite{BHMS24} the following were shown:
 
\begin{theorem}[\cite{BHMS24}]
\label{upperbound}
For $1 \le k \le d <n, P(n,d) \le P(n-k,d) \cdot \binom{n}{k}$ 
\end{theorem}

Let $n = 2d$ and $k=d$. Since $P(d,d)=1$, we obtain the following.

\begin{corollary}[\cite{BHMS24}]
\label{ub2}
    For every integer $d\ge1$,
\[
  P(2d,d) \le \binom{2d}{d}.
\]
\end{corollary}

\begin{theorem}[\cite{BHMS24}] 
\label{recursion_2}
For all $n \ge 4$, $P(n,2) \ge P(n-2,2) \binom{n}{2}$. 
\end{theorem}

For the case $d = 2$, Theorems \ref{upperbound} and \ref{recursion_2} combine to give the recurrence 

\noindent $P(n,2) = P(n-2,2)\binom{n}{2}$.  Now a straightforward induction gives the following result from \cite{BHMS24}.

\begin{corollary}[\cite{BHMS24}] 
\label{Two}
$P(n,2) = \frac{n!}{2^{\lfloor{n/2}\rfloor}}$.
\end{corollary}

We now explore whether exact results can be achieved for other values of $d$. Consider the special case $d=\frac{n}{2}$:

We prove the following exact formula by an explicit construction.

\begin{theorem}\label{thm:diagonal}
For every integer $d\ge1$,
\[
  P(2d,d)=\binom{2d}{d}.
\]
\end{theorem}

We begin with an elementary path-counting observation. A \emph{unit-step path}
is a finite sequence of integers $X(0),\ldots,X(L)$ satisfying
$|X(i+1)-X(i)|=1$ for every $0\le i<L$. Thus each step is either
an up-step ($+1$) or a down-step ($-1$), and its \emph{level} is its
initial height $X(i)$.

\begin{lemma}\label{lem:ordered-paths}
Let $A=(A(i))_{i=0}^{L}$ and $B=(B(i))_{i=0}^{L}$ be two
unit-step paths of the same length $L$; that is,
$|A(i+1)-A(i)|=|B(i+1)-B(i)|=1$ for $0\le i<L$. Suppose that
\[
 A(i)\le B(i)\quad(0\le i\le L),\qquad
 A(L)=A(0)-1,\qquad B(L)=B(0)+1.
\]
For an integer $h$, let $U$ count the up-steps of $A$ whose levels are
at least $h$, and let $D$ count the down-steps of $B$ whose levels are
at least $h+1$. Then $U\le D$.
\end{lemma}

\begin{proof}
Let $E_A$ be the number of steps of $A$ with both endpoints at least
$h$, and define $E_B$ analogously. Since $A(i)\le B(i)$ at every time,
\begin{equation}\label{eq:edge-comparison}
 E_A\le E_B.
\end{equation}
For any integer-valued path $X$, set $X_h(i)=\max\{X(i),h\}$.
The nonconstant steps of $X_h$ are precisely the steps of $X$ whose
endpoints are both at least $h$; they remain increments of $+1$ or
$-1$. Write $U_X$ and $D_X$ for their numbers of up-steps and
down-steps. Thus
\[
 U_X+D_X=E_X,\qquad
 U_X-D_X=X_h(L)-X_h(0).
\]
Because $A(L)=A(0)-1$, the last difference is either $-1$ or $0$.
Therefore $U=U_A=\lfloor E_A/2\rfloor$.
Likewise, $B(L)=B(0)+1$ implies that
$B_h(L)-B_h(0)$ is either $0$ or $1$, and hence
$D=D_B=\lfloor E_B/2\rfloor$.
The assertion follows from \eqref{eq:edge-comparison}.
\end{proof}

\begin{figure}[tbp]
\centering
\begin{tikzpicture}[x=0.82cm,y=0.67cm,
  every node/.style={font=\small},line cap=round,line join=round]
  \draw[gray!65,densely dotted] (-0.15,2)--(7.3,2);
  \node[above] at (6.90,2.02) {$h=2$};
  \draw[black,very thick]
    (0,1)--(1,2)--(2,3)--(3,2)--(4,3)--(5,2)--(6,1)--(7,0);
  \draw[black,thick,dashed]
    (0,3)--(1,4)--(2,3)--(3,4)--(4,3)--(5,4)--(6,3)--(7,4);
  \draw[black,very thick] (1,2)--(2,3) (3,2)--(4,3);
  \node[fill=white,inner sep=1pt] at (1.38,2.65) {$\scriptstyle U$};
  \node[fill=white,inner sep=1pt] at (3.40,2.65) {$\scriptstyle U$};
  \node[fill=white,inner sep=1pt] at (1.65,3.60) {$\scriptstyle D$};
  \node[fill=white,inner sep=1pt] at (3.65,3.60) {$\scriptstyle D$};
  \node[fill=white,inner sep=1pt] at (5.65,3.60) {$\scriptstyle D$};
  \foreach \i in {0,...,7} {
    \draw[gray!60] (\i,-0.15)--(\i,-0.26);
    \node[below] at (\i,-0.27) {$\i$};
  }
  \node[anchor=east] at (-0.2,1) {$A(0)$};
  \node[anchor=east] at (-0.2,3) {$B(0)$};
  \node[anchor=west] at (7.12,0) {$A(L)$};
  \node[anchor=west] at (7.12,4) {$B(L)$};
\end{tikzpicture}
\caption{Illustration of Lemma~\ref{lem:ordered-paths} with $L=7$ and
$h=2$. The solid path $A$ lies at or below the dashed path $B$.
The steps marked $U$ are the two up-steps of $A$ starting at height
at least $h$; the steps marked $D$ are the three down-steps of $B$
starting at height at least $h+1$. Thus $U=2\le3=D$.
The counts of edges with both endpoints at height at least $h$ are
$E_A=4$ and $E_B=7$.}
\label{fig:ordered-paths}
\end{figure}
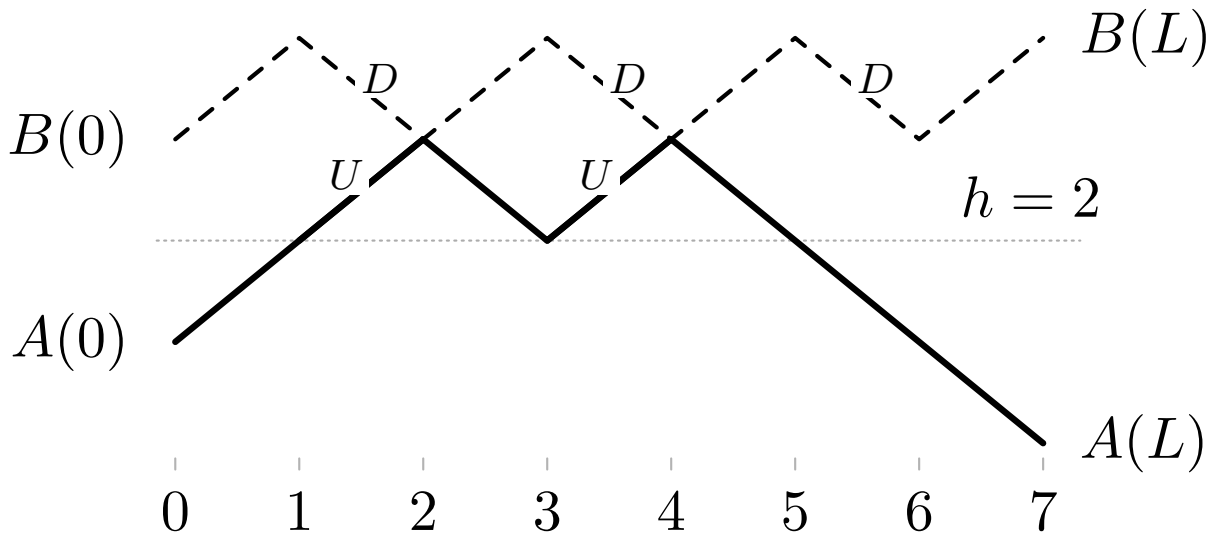

\begin{proof}[Proof of Theorem~\ref{thm:diagonal}]
For a permutation $\sigma$ on $[2d]$, let
$H(\sigma)=\{x\in\{0,\ldots,2d-1\}:\sigma(x)>d\}$.

\smallskip
\noindent\emph{Construction.}
For each $d$-element subset $S\subseteq\{0,\ldots,2d-1\}$,
form the path $P_S$ by setting $P_S(0)=0$ and
\[
 P_S(x+1)-P_S(x)=
 \begin{cases}
  1,&x\in S,\\
 -1,&x\notin S,
 \end{cases}
 \qquad 0\le x<2d.
\]
Thus $P_S(2d)=0$. Rank the $d$ up-steps in increasing
lexicographic order of $(P_S(x),-x)$, and rank the $d$ down-steps
in increasing lexicographic order of $(P_S(x),x)$.
In other words, steps of each type are ordered by increasing level,
with ties broken from right to left for up-steps and from left to
right for down-steps. Let $r_S(x)\in[d]$ be the rank of step $x$
among steps of its type, and define
\begin{equation}\label{eq:construction}
 \sigma_S(x)=
 \begin{cases}
 d+r_S(x),&x\in S,\\
 r_S(x),&x\notin S.
 \end{cases}
\end{equation}
Each $\sigma_S$ is a permutation of $[2d]$, with
$H(\sigma_S)=S$. In particular, the $\binom{2d}{d}$ constructed
permutations are distinct.

\smallskip
\noindent\emph{Distance verification.}
Fix distinct $d$-subsets $S,S'$ and write $P=P_S$ and $Q=P_{S'}$.
The difference $\Delta(i)=P(i)-Q(i)$ starts and ends at zero, and its
increments belong to $\{-2,0,2\}$. Since $S\ne S'$, $\Delta$ is
not identically zero. Interchanging $S$ and $S'$ if necessary, we may
assume that $M=\max_i\Delta(i)\ge2$.

Let $t$ be the first step at which $\Delta$ reaches $M$, that is,
\[
 t=\min\{x: \Delta(x+1)=M\}.
\]
By minimality and parity, $\Delta(t)=M-2$, and the $t^{th}$ step is
an up-step of $P$ and a down-step of $Q$. In particular,
\begin{equation}\label{eq:high-low}
 t\in S\setminus S'.
\end{equation}
Put $s=M-2$ and $\widetilde Q=Q+s$. Then
\begin{align}
 P(i)&\le\widetilde Q(i) &&(0\le i\le t),\label{eq:prefix}\\
 P(i)&\le\widetilde Q(i)+2 &&(0\le i\le2d).\label{eq:global}
\end{align}
Moreover, $P(t)=\widetilde Q(t)=h$, say, and the selected steps are
$h\to h+1$ in $P$ and $h\to h-1$ in $\widetilde Q$.

Delete step $t$ from each of these two paths. To reconnect the
remaining steps, translate the suffix of $P$ after step $t$
downward by one unit, and translate the corresponding suffix of
$\widetilde Q$ upward by one unit. More explicitly, define two paths
$A,B$ on $\{0,\ldots,2d-1\}$ by
\begin{equation}\label{eq:deleted-paths}
 (A(i),B(i))=
 \begin{cases}
 (P(i),\widetilde Q(i)),&0\le i\le t,\\
 (P(i+1)-1,\widetilde Q(i+1)+1),&t<i\le2d-1.
 \end{cases}
\end{equation}
Figure~\ref{fig:step-deletion} illustrates the deletion-and-shift operation.
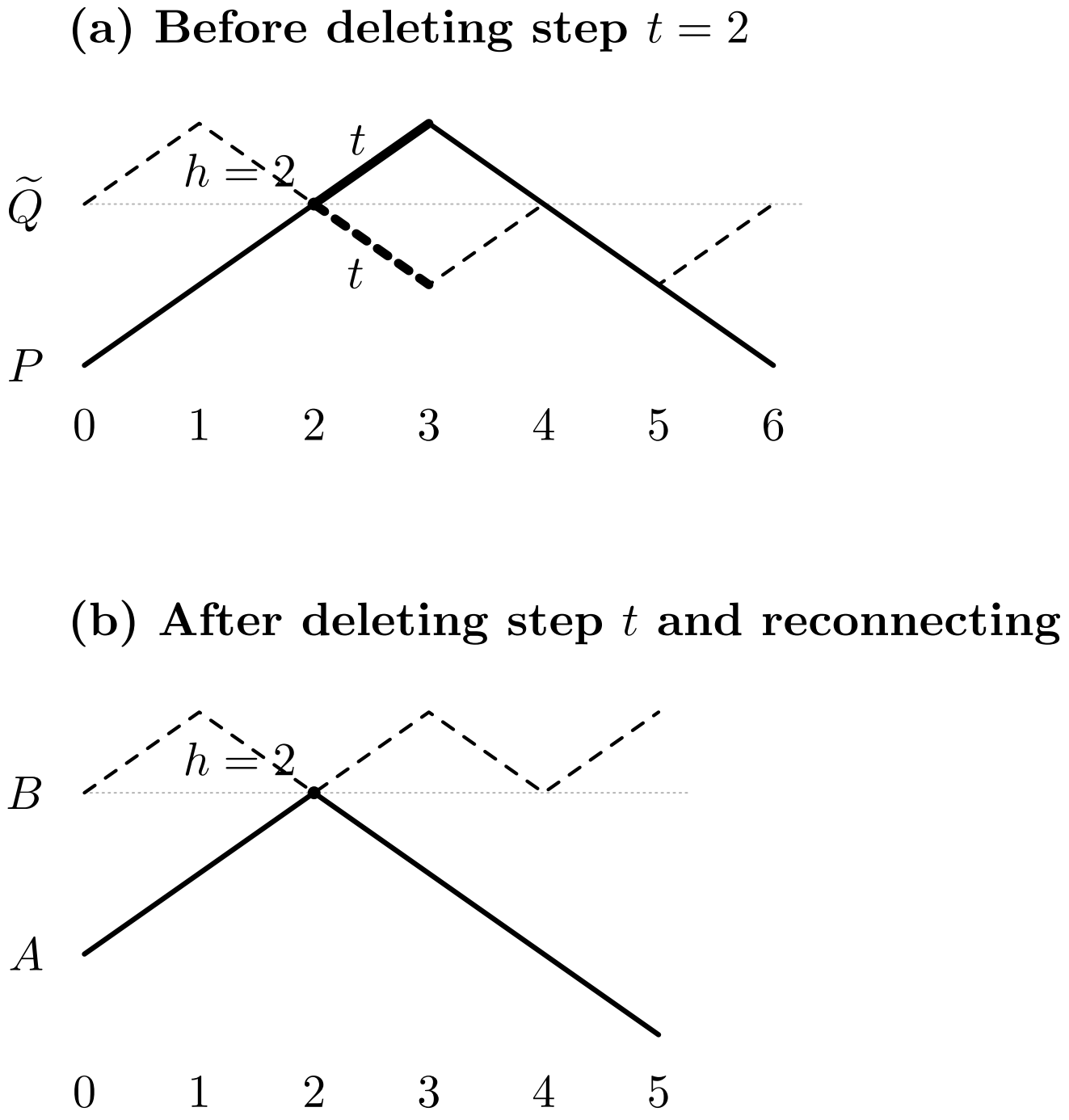
\begin{figure}[tbp]
\centering
\begin{tikzpicture}[x=0.94cm,y=0.66cm,
 every node/.style={font=\small},line cap=round,line join=round]
  \node[anchor=west,font=\small\bfseries] at (-0.3,4.15)
    {(a) Before deleting step $t=2$};
  \draw[gray!55,densely dotted] (0,2)--(6.25,2);
  \draw[very thick] (0,0)--(1,1)--(2,2)--(3,3)--(4,2)--(5,1)--(6,0);
  \draw[thick,dashed] (0,2)--(1,3)--(2,2)--(3,1)--(4,2)--(5,1)--(6,2);
  \draw[line width=2.1pt] (2,2)--(3,3);
  \draw[line width=2.1pt,dashed] (2,2)--(3,1);
  \node[anchor=east] at (-0.20,0) {$P$};
  \node[anchor=east] at (-0.20,2) {$\widetilde Q$};
  \node[above left,fill=white,inner sep=1pt] at (2.50,2.55) {$t$};
  \node[below left,fill=white,inner sep=1pt] at (2.48,1.38) {$t$};
  \fill (2,2) circle (1.5pt);
  \node[above left] at (2,2) {$h=2$};
  \foreach \i in {0,...,6} {\node[below] at (\i,-0.33) {$\i$};}
  \begin{scope}[shift={(0,-7.3)}]
    \node[anchor=west,font=\small\bfseries] at (-0.3,4.1)
      {(b) After deleting step $t$ and reconnecting};
    \draw[gray!55,densely dotted] (0,2)--(5.25,2);
    \draw[very thick] (0,0)--(1,1)--(2,2)--(3,1)--(4,0)--(5,-1);
    \draw[thick,dashed] (0,2)--(1,3)--(2,2)--(3,3)--(4,2)--(5,3);
    \fill (2,2) circle (1.5pt);
    \node[above left] at (2,2) {$h=2$};
    \node[anchor=east] at (-0.20,0) {$A$};
    \node[anchor=east] at (-0.20,2) {$B$};
    \foreach \i in {0,...,5} {\node[below] at (\i,-1.30) {$\i$};}
  \end{scope}
\end{tikzpicture}
\caption{Deletion-and-shift argument for $d=3$,
$S=\{0,1,2\}$ and $S'=\{0,3,5\}$.
In (a), $P=(0,1,2,3,2,1,0)$ (solid) and
$\widetilde Q=(2,3,2,1,2,1,2)$ (dashed), where
$M=4$, $s=2$, $t=2$, and $h=2$.
The two highlighted steps at $t$ are opposite.
Deleting them and translating the remaining suffixes by $-1$ and $+1$,
respectively, gives the paths $A=(0,1,2,1,0,-1)$ and
$B=(2,3,2,3,2,3)$ in (b).  In particular, $A(i)\le B(i)$
at every time, so Lemma~\ref{lem:ordered-paths} applies.}
\label{fig:step-deletion}
\end{figure}

The two definitions join consistently at $i=t$, since
$P(t+1)-1=\widetilde Q(t+1)+1=h$.
Inequalities \eqref{eq:prefix} and \eqref{eq:global} imply
\begin{equation}\label{eq:path-order}
 A(i)\le B(i)\qquad(0\le i\le2d-1).
\end{equation}
Also,
\[
 A(0)=0,\quad A(2d-1)=-1,\qquad
 B(0)=s,\quad B(2d-1)=s+1.
\]
Thus the paths $A$ and $B$ satisfy the hypotheses of
Lemma~\ref{lem:ordered-paths}.

It remains to identify the quantities counted by that lemma.
Set
\[
 u=d-r_S(t),\qquad v=d-r_{S'}(t).
\]
By the ranking rule for up-steps, $u$ counts the up-steps of $P$
preceding $t$ with level at least $h$, together with the up-steps
following $t$ with level at least $h+1$.
After deleting step $t$ and shifting the suffix downward, these
are exactly the up-steps of $A$ at level at least $h$.
Likewise, the down-step ranking rule shows that $v$ counts the
down-steps of $\widetilde Q$ preceding $t$ with level at least $h+1$,
together with those following $t$ with level at least $h$.
The shift of the suffix upward makes these exactly the down-steps
of $B$ at level at least $h+1$.
Here the vertical translation from $Q$ to $\widetilde Q$ does not
change any ranks.
Applying Lemma~\ref{lem:ordered-paths} with threshold $h$ gives
\[
 u\le v,
 \qquad\text{and hence}\qquad
 r_S(t)\ge r_{S'}(t).
\]
Finally, \eqref{eq:construction} and \eqref{eq:high-low} yield
\[
 \sigma_S(t)-\sigma_{S'}(t)
 =d+r_S(t)-r_{S'}(t)\ge d.
\]
Therefore $d(\sigma_S,\sigma_{S'})\ge d$ for every pair
$S\ne S'$, proving
$P(2d,d)\ge\binom{2d}{d}$. Combined with Corollary  \ref{ub2} this establishes the theorem.
\end{proof}

\begin{conjecture} \label{binom}  
For all integer pairs $(n,d)$, such
that $n$ is divisible by $d$,
$P(n,d) = \binom{n}{d} \cdot P(n-d,d).$ 
\end{conjecture}

For example, if Conjecture \ref{binom} is true, for $d=k=3$, then we have, from Theorem \ref{upperbound}, the following optimum result. For all $n$, with $n = 3 \cdot m$, for some $m \ge 1$, $P(n,3) = \frac{n!}{6^{n/3}}$.

 Conjecture \ref{binom} is true for pairs (6,3), (9,3), (12,3), (8,4) and (12,4). Moreover, each of $P(6,3)=20$, $P(7,3)=\binom{7}{3} \cdot 3=105$,  $P(9,3)=1680$, $P(12,3) = \binom{12}{3}\binom{9}{3}\binom{6}{3}= 369,600$, $P(7,4)=\binom{7}{4}=35$, $P(9,4)=\binom{9}{4}\cdot 3=126\cdot 3=378$, $P(12,4) = \binom{12}{4}\cdot \binom{8}{4}=495 \cdot 70 = 34,650$, $P(7,3)=105$, $P(8,5)=35$, $P(9,5)=\binom{9}{5}=126$, $P(11,5)=\binom{11}{5}\cdot 3=1,386$ $P(10,6)=\binom{10}{6}=252$ are exact results. They were obtained by our computation, except for the computation of $P(12,3)$, which was done by Anthropic's agent Claude.

\begin{table}[htb]
{\small
\caption {Lower Bounds for $P(n,d)$;  values in bold font are exact} 
\label{Computation}
\renewcommand{\arraystretch}{1.5}

\begin{tabular}{|r|r|r|r|r|r|r|r|r|}
\hline
$n/d$ & 3 & 4 & 5 & 6 & 7&8&9&10\\ [0.5ex] 
\hline

4 &$\pmb {3}$&1&&&&&&\\[0.5ex]

\hline 

5 & $\pmb{\binom{5}{3}}$ & {\bf 3} &1&&&&&\\ [0.5ex] 

\hline
6 & $\pmb{\binom{6}{3}}$ & {\bf 10}&{\bf 3}&1&&&&\\ [0.5ex] 

\hline
7 & $\pmb{\binom{7}{3}P(4,3)}$ & $\pmb {\binom{7}{4}}$&{\bf 10}&{\bf 3}&1&&&\\ [0.5ex] 

\hline
8 &504&$\pmb {\binom{8}{4}}$&$\pmb {35}$&$\pmb{10}$&$\pmb{3}$&1&&\\ [0.5ex] 
\hline
9 &$\pmb {\binom{9}{3}\binom{6}{3}}$&$\pmb {\binom{9}{4}P(5,4)}$&$\pmb {\binom{9}{5}}$&36&{\bf 10}&{\bf 3}&1&\\ [0.5ex] 
\hline
10 &11,603&1,770&$\pmb {\binom{10}{5}}$&$\pmb {\binom{10}{6}}$&36&{\bf 10}&{\bf 3}&1 \\ [0.5ex] 
\hline
11 &62,477&8,550&$\pmb {\binom{11}{5}P(6,5)}$&451&126&36&{\bf 10}&{\bf 3}\\ [0.5ex] 
\hline
12&$\pmb {\binom{12}{3}\binom{9}{3}\binom{6}{3}}$&$\pmb {\binom{12}{4}\binom{8}{4}}$&5,390&$\pmb {\binom{12}{6}}$&451&126&36&{\bf 10}
\\ [0.5ex] 
\hline
13&1,848,600&182,435&17,160
&5,081&1,365&451&126&36\\
\hline
14&11,081,916&729,740&81,888&15,263&$\pmb {\binom{14}{7}}$&1,365&451&126\\ [0.5ex] 
\hline
15&142,446,000&3,887,796&392,033&53,100&12,870&3,840&1,365&451\\ [0.5ex] 
\hline 
16&332,457,480&15,551,184&1,898,103&257,400&41,580&$\pmb {\binom{16}{8}}$&4,410&1,365\\
\hline
17&$\approx8.98\times10^8$&57,153,600&7,309,890&1,039,500&190,512&48,620&12,870&4,410\\
\hline
18&$\approx5.39\times 10^9$&514,382,400&30,369,648&3,118,500&900,900&152,430&$\pmb {\binom{18}{9}}$&15,785\\
\hline
19&$\approx7\times 10^{10}$&$\approx2.6\times 10^9$&$\approx2.3\times10^8$&21,829,500&4,324,320&698,544&145,860&48,620\\
\hline
20&$\approx4.9\times10^{11}$ & $\approx1.3\times 10^{10}$&$\approx9.3\times 10^8$&$1.34\times10^8$&$\approx1.7\times10^7$&$\approx3.2\times10^6$&533,505&$\pmb {\binom{20}{10}}$\\
\hline
 \hline
\end{tabular}
}
\end{table}

Table \ref{Computation} lists (in bold) exact values of $P(n,d)$ as well as the best lower bounds for $P(n,d)$ known to us.  
\section{Acknowledgments}
 The construction and proof of Theorem \ref{thm:diagonal} were suggested by Anthropic's agent Claude after we gave it our guidance and training. The proof that appears here is ours and we
 are responsible for its correctness. 

Many of the lower bounds in Table 1 are
obtained by theorems
in \cite{Klove10} \cite{BHMS24}. In addition, the diagonals $P(n,n-1)$ and $P(n,n-2)$, for all n, are exact as
shown in \cite{Klove10} and \cite{BHMS24}.

Mr. Reynout Vos published in Zenodo in September, 2026 a certificate for a (7,4) array with 34 elements entitled "A 34-word permutation code of length 7 with minimum Chebyshev distance 4" found by Open AI and Anthropic's Claude.


\end{document}